\documentclass[11pt]{amsart}
\usepackage[margin=1in]{geometry}

\usepackage{amssymb}
\usepackage{amsthm}
\usepackage{amsmath}
\usepackage{microtype}
\usepackage{mathrsfs}
\usepackage{amsbsy}
\usepackage{bm}
\usepackage{hyperref}
\usepackage{tikz}
\usetikzlibrary{arrows.meta}
\usepackage{array}
\usepackage{enumerate}
\IfFileExists{bbm.sty}{\usepackage{bbm}}{}
\usepackage{comment}
\usepackage{mathtools}
\usepackage{tabu}
\usepackage{makecell}
\usepackage{colortbl}
\usepackage{xcolor}

\IfFileExists{mathabx.sty}{%
\DeclareFontFamily{U}{mathx}{}
\DeclareFontShape{U}{mathx}{m}{n}{<-> mathx10}{}
\DeclareSymbolFont{mathx}{U}{mathx}{m}{n}
\DeclareMathAccent{\widecheck}{0}{mathx}{"71}
}{\let\widecheck\check}

\definecolor{LightBlue}{rgb}{0,0.8,1}
\definecolor{Green}{rgb}{0,0.863,0}
\definecolor{DarkGreen}{rgb}{0,0.5,0}
\definecolor{MildGreen}{rgb}{0,0.784,0}
\definecolor{Turquoise}{rgb}{0,0.68,0.38}
\definecolor{NormalGreen}{rgb}{0,0.8,0}
\definecolor{LightGreen}{rgb}{0,0.922,0}
\definecolor{Magenta}{rgb}{0.784,0,0.784}
\definecolor{Yellow}{rgb}{0.95,0.95,0}
\definecolor{lavender}{rgb}{0.4,0,1}
\definecolor{peach}{rgb}{1,0.43,0.39}
\definecolor{DarkPink}{rgb}{1,0,0.45}
\definecolor{NewBlue}{rgb}{0,0.3,0.8}
\definecolor{Teal}{rgb}{0,0.784,0.784}
\definecolor{Gold}{rgb}{0.929,0.784,0.392}

\hypersetup{colorlinks=true, citecolor=LightBlue, linkcolor=NewBlue,urlcolor=NewBlue}

\hypersetup{pdftitle={Schubert Positivity for the Inhomogeneous TASEP on a Ring}}

\usepackage{hhline}
\allowdisplaybreaks
\usepackage[noadjust]{cite}

\usepackage{caption}
\usepackage[noabbrev,capitalise,nameinlink]{cleveref}
\crefname{conjecture}{Conjecture}{Conjectures}
\crefname{example}{Example}{Examples}
\crefname{remark}{Remark}{Remarks}
\crefname{proposition}{Proposition}{Propositions}
\crefname{lemma}{Lemma}{Lemmas}

\newtheorem{theorem}{Theorem}[section]
\newtheorem{proposition}[theorem]{Proposition}
\newtheorem{corollary}[theorem]{Corollary}
\newtheorem{conjecture}[theorem]{Conjecture}
\newtheorem{question}[theorem]{Question}

\newtheorem{lemma}[theorem]{Lemma}

\theoremstyle{definition}

\newtheorem{remark}[theorem]{Remark}
\newtheorem{example}[theorem]{Example}

\usepackage{etoolbox}

\newcommand{\includeSymbol}[1]{\ensuremath{%
	\mathchoice
		{\raisebox{-.4mm}{\includegraphics[height=2.1ex]{#1}}}
		{\raisebox{-.4mm}{\includegraphics[height=2.1ex]{#1}}}
		{\raisebox{-.3mm}{\includegraphics[height=1.6ex]{#1}}}
		{\raisebox{-.2mm}{\includegraphics[height=1ex]{#1}}}
}}

\robustify{\includeSymbol}

\newcommand{\SSS}{\mathfrak{S}}

\newcommand{\ZZ}{\mathbb{Z}}

\newcommand{\dfn}[1]{\textcolor{Turquoise}{\emph{#1}}}

\newcommand{\bx}{\mathbf{x}}
\newcommand{\by}{\mathbf{y}}
\newcommand{\bz}{\mathbf{z}}
\newcommand{\bt}{\mathbf{t}}
\newcommand{\br}{\mathbf{r}}
\newcommand{\mb}{\mathbf{b}}
\newcommand{\CC}{\mathbb{C}}
\newcommand{\Fl}{\mathrm{Fl}}
\newcommand{\cA}{\mathcal{A}}
\newcommand{\cB}{\mathcal{B}}
\newcommand{\cE}{\mathcal{E}}
\newcommand{\cF}{\mathcal{F}}
\newcommand{\cL}{\mathcal{L}}
\newcommand{\ctop}{c_{\mathrm{top}}}
\DeclareMathOperator{\rank}{rank}

\DeclareMathOperator{\rev}{rev}

\newcommand{\bu}{\mathbf{u}}

\newcommand{\bzeta}{\boldsymbol{\zeta}}

\newcommand{\cR}{\mathcal R}

\newcommand{\cD}{\mathcal D}

\newcommand{\eid}{\mathrm{id}}
\newcommand{\wbar}{\overline{w}}
\newcommand{\ssb}[1]{\SSS_{#1}(\bx;-\bu)}

\crefname{corollary}{Corollary}{Corollaries}
\crefname{question}{Question}{Questions}

\newcommand{\mlq}{\operatorname{MLQ}}
\newcommand{\wt}{\operatorname{wt}}

\newcommand{\zer}{\mathbf 0}

\begin{document}

\title[Schubert Positivity for the Inhomogeneous TASEP]{Schubert Positivity for the\\ Inhomogeneous TASEP on a Ring}
\author{Colin Defant}
\address{Axiom Math, 124 University Avenue, Palo Alto, CA 94301, USA}
\email{colin@axiommath.ai}
\date{}

\begin{abstract}
In the \emph{inhomogeneous multispecies TASEP}, $n$ particles labeled $1,\ldots,n$ occupy $n$ sites on a ring. Whenever particle $i$ is immediately followed in clockwise order by particle $j$ with $i<j$, the two particles swap positions at rate $x_i+u_{n+1-j}$. We prove that each suitably normalized steady state probability is a nonnegative integer linear combination of products $\mathfrak S_\sigma(\mathbf x)\mathfrak S_\tau(\mathbf u)$ of Schubert polynomials. This continues to hold after we divide out the largest product of jump rates. This proves conjectures of Lam and Williams and of Cantini.

We use Cantini's exchange equations to obtain a coefficient formula for a deformation of the steady state probabilities. We then construct a tower of projective bundles that allows us to interpret the coefficient extraction in our formula as a pushforward. This leads to a geometric interpretation of the Schubert coefficients and to a Schubert positivity result for multiline queues with marked vacancies. 

The main results in this paper were formalized in Lean by AxiomProver. 
\end{abstract}

\maketitle

\section{Summary}

The stationary distributions of many interacting particle systems are governed by remarkable families of polynomials. For example, the steady state probabilities of the multispecies ASEP on a ring \cite{CdGW,CMW} and of the inhomogeneous $t$-PushTASEP \cite{AMW} are closely tied to Macdonald polynomials, and the partition functions of these processes are specializations of symmetric Macdonald polynomials. In a similar way, the multispecies ASEP with open boundaries is governed by Koornwinder polynomials \cite{Can17,CGdGW,CW}. Such connections are valuable in both directions. The polynomials explain structure in the stationary distributions that would be difficult to see otherwise, and the particle systems have in turn led to new combinatorial formulas for the polynomials, such as the multiline queue formula for Macdonald polynomials \cite{CMW}. We refer to \cite{Def} and the references therein for further examples. The present article fits into the same theme. We study a Markov chain whose steady state probabilities are closely related to Schubert polynomials, and we use the geometry of flag varieties to explain this relationship.

Consider $n$ particles labeled $1,\ldots,n$ occupying $n$ sites on a ring (i.e., cycle). Whenever particle $i$ is immediately followed in clockwise order by particle $j$ with $i<j$, the two particles swap positions at rate $x_i+u_{n+1-j}$. Thus, each particle moves clockwise by jumping over particles with larger labels, and the rate of each jump is the sum of a contribution from the particle that jumps and a contribution from the particle that gets jumped. We can read the labels of the particles in clockwise order starting at a fixed site to obtain a permutation in the symmetric group $S_n$. This Markov chain is known as the \dfn{inhomogeneous multispecies totally asymmetric simple exclusion process (inhomogeneous TASEP) on a ring}.

Suppose $n=3$, and write $p_w$ for the steady state probability of $w\in S_3$. By cyclic symmetry, we need only determine $p_{123}$ and $p_{132}$. We can leave the state $123$ by swapping either $1$ and $2$ or $2$ and $3$, whereas the only way to enter this state is to swap $1$ and $3$ in the state $321$. Thus,
\[(x_1+u_2+x_2+u_1)p_{123}=(x_1+u_1)p_{321}=(x_1+u_1)p_{132}.\]
It follows that $p_{123}$ and $p_{132}$ are proportional to
$x_1+u_1$ and $x_1+x_2+u_1+u_2$,
respectively. Each of these polynomials is the sum of a Schubert polynomial in the $x_i$'s and a Schubert polynomial in the $u_i$'s.

Lam and Williams \cite{LW} studied the case in which all of the $u_i$'s are $0$, meaning the rate at which a particle jumps depends only on its own label. They conjectured that, after we multiply all of the steady state probabilities by a certain normalization factor, each is a nonnegative integer linear combination of Schubert polynomials. Cantini \cite{Can} introduced the second family of parameters and conjectured that the resulting polynomials have nonnegative integer coefficients.

Our main result (\cref{thm:main}) shows that the observation we made above for $3$ particles persists in a remarkable way for every $n$. Namely, each steady state weight is a nonnegative integer linear combination of products of a Schubert polynomial in the $x_i$'s and a Schubert polynomial in the $u_i$'s. This remains true after we divide out the largest product of jump rates. In particular, we prove the conjectures of Lam and Williams and of Cantini.

Kim and Williams \cite[Section~11]{KW} suggested that one might be able to prove Schubert positivity by associating a variety to each state of the TASEP. To construct such a variety, we first use the exchange equations of Cantini to express each steady state weight, up to some easily described factors, as a coefficient of a product. Some of the factors $\zeta_j-\zeta_i$ in the Vandermonde determinant appear in this product, and the permutation determines which ones appear. As we will see, the missing factors tell us how to construct our variety.

\subsection{Outline}
We state our main results in \cref{sec:intro} and establish the coefficient formula in \cref{sec:formula}. In \cref{sec:tower}, we interpret the coefficient extraction as a pushforward along a tower of projective bundles and prove our Schubert positivity results. In \cref{sec:marks}, we explain what \cref{thm:marks} says about multiline queues with marked vacancies and about the stoned inhomogeneous TASEP. We conclude in \cref{sec:questions} with questions about the Schubert coefficients, including a conjecture on when the expansion in both alphabets is multiplicity-free.

\section{Detailed Introduction}\label{sec:intro}

\subsection{The Inhomogeneous TASEP}
Fix an integer $n\geq 3$. For each nonnegative integer $a$, let $[a]=\{1,\ldots,a\}$. Our convention is that $[0]=\emptyset$. We identify a permutation $w\in S_n$ with its one-line notation $w_1\cdots w_n$, where $w_i=w(i)$. Let $\eid_n=12\cdots n$ be the identity permutation in $S_n$.

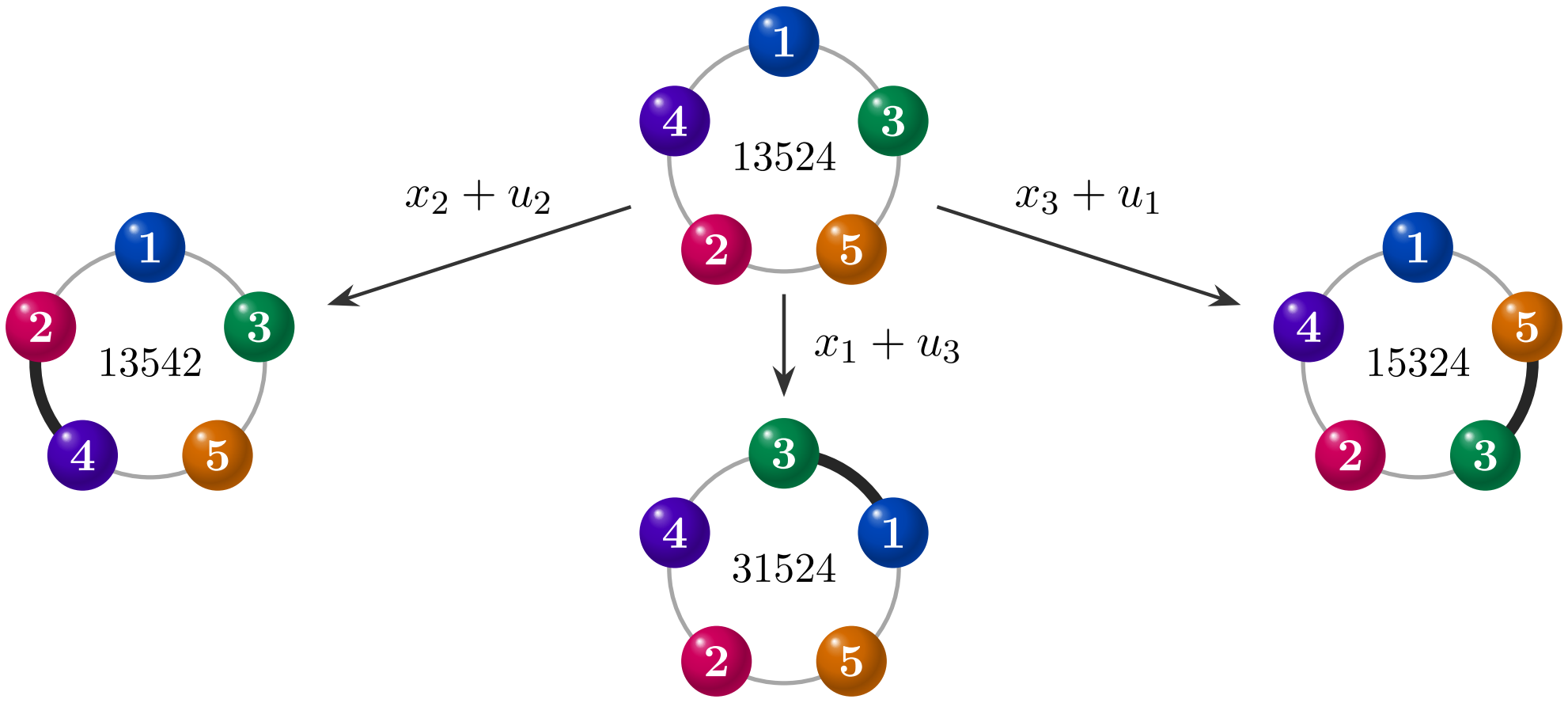
\begin{figure}[!htb]
\centering
\begin{tikzpicture}[
  particle/.style={circle,minimum size=5.9mm,inner sep=0pt,anchor=center,
    text=white,text height=.65em,text depth=0pt,shading=particle gloss},
  jump/.style={-{Stealth[length=2.6mm,width=1.9mm]},line width=.85pt,black!80}]
  \colorlet{particle1}{NewBlue!90!black}
  \colorlet{particle2}{DarkPink!81!black}
  \colorlet{particle3}{Turquoise!78!black}
  \colorlet{particle4}{lavender!72!black}
  \colorlet{particle5}{orange!83!black}
  \pgfdeclareradialshading[particlecolor]{particle gloss}{\pgfpoint{-12.5bp}{14.5bp}}{%
    color(0bp)=(white);
    color(1.5bp)=(particlecolor!24!white);
    color(4bp)=(particlecolor!78!white);
    color(9bp)=(particlecolor);
    color(17bp)=(particlecolor!94!black);
    color(26bp)=(particlecolor!69!black);
    color(31bp)=(particlecolor!82!black);
    color(50bp)=(particlecolor!60!black)}
  \newcommand{\drawstate}[4]{%
    \begin{scope}[shift={(#1,#2)}]
      \draw[black!35,line width=1pt] (0,0) circle (9.6mm);
      \ifnum#4>0
        \draw[black!85,line width=2.8pt]
          ({162-72*#4}:.96) arc[start angle={162-72*#4},delta angle=-72,radius=.96];
      \fi
      \foreach \p [count=\i] in {#3}{
        \colorlet{particlecolor}{particle\p}
        \node[particle] at ({162-72*\i}:.96) {$\boldsymbol{\p}$};
      }
      \node[font=\small] at (0,0) {$\foreach \p in {#3}{\p}$};
    \end{scope}}
  \drawstate{0}{0}{1,3,5,2,4}{0}
  \drawstate{-5.3}{-1.72}{1,3,5,4,2}{4}
  \drawstate{0}{-3.44}{3,1,5,2,4}{1}
  \drawstate{5.3}{-1.72}{1,5,3,2,4}{2}
  \draw[jump] (-1.28,-.42) -- node[above=6pt,text=black] {$x_2+u_2$} (-3.82,-1.24);
  \draw[jump] (0,-1.15) -- node[right=3pt,text=black] {$x_1+u_3$} (0,-2.01);
  \draw[jump] (1.28,-.42) -- node[above=6pt,text=black] {$x_3+u_1$} (3.82,-1.24);
\end{tikzpicture}
\caption{The transitions from $13524$. We read each ring clockwise from the top. The thick arc joins the two particles that have just swapped positions.}\label{fig:dynamics}
\end{figure}

We will use two alphabets $\bx=(x_1,\ldots,x_{n-1})$ and $\bu=(u_1,\ldots,u_{n-1})$. It will be convenient to write $v_h=u_{n+1-h}$ for $2\leq h\leq n$. Consider $n$ sites arranged in a ring, numbered $1,\ldots,n$ in clockwise order. Each site is occupied by a single particle, and the particles are labeled with the distinct elements of $[n]$. The state of the system is the permutation $w\in S_n$ in which $w_i$ is the label of the particle occupying site $i$. The \dfn{inhomogeneous TASEP} is the continuous-time Markov chain on $S_n$ in which we swap the entries $w_i=p$ and $w_{i+1}=h$ at rate
\[x_p+v_h=x_p+u_{n+1-h}\]
whenever $p<h$. Here and throughout the article, we interpret the subscripts of the entries of $w$ modulo $n$. In particular, the jump rates are precisely the linear forms $x_p+u_k$ with $p+k\leq n$. See \cref{fig:dynamics} for the three possible transitions from the state $13524$.

When the jump rates are positive, this Markov chain is irreducible \cite{Can,LW}, so it has a unique stationary distribution. We will view the $x_p$'s and $u_k$'s as indeterminates. Following Cantini \cite{Can}, we multiply all of the steady state probabilities by the same quantity to obtain the \dfn{steady state weights} $\psi_w=\psi_w(\bx,\bu)$, normalized so that
\begin{equation}\label{eq:normalization}
 \psi_{\eid_n}=\prod_{1\leq p<h\leq n}(x_p+v_h)^{h-p-1}.
\end{equation}
Cantini proved that these weights are polynomials. They are homogeneous of degree $\binom n3$ since rescaling all of the rates by the same quantity preserves the stationary distribution. Note that $\psi_w=\psi_{w'}$ whenever $w'$ is a cyclic shift of $w$. Our $x_p$ and $v_h$ are $\tau_p$ and $-\nu_h$ in \cite{Can}, and our $u_k$ is $-y_k$ in \cite{KW}.

\subsection{Schubert Polynomials}
Let $s_i$ denote the transposition $(i\,\,i+1)$. Then $ws_i$ is obtained from $w$ by interchanging the entries in positions $i$ and $i+1$. The \dfn{divided difference operator} $\partial_i^{\bx}$ acts on polynomials in $\bx$ and $\by$ via
\[\partial_i^{\bx} f=\frac{f-s_i f}{x_i-x_{i+1}},\]
where $s_i$ acts on $f$ by interchanging $x_i$ and $x_{i+1}$. Here we allow both alphabets to contain arbitrarily many variables. Let $\ell(\sigma)$ denote the number of inversions of $\sigma$.

Recall that we can define the \dfn{double Schubert polynomials} $\SSS_\sigma(\bx;\by)$ for $\sigma\in S_N$ recursively by setting
\[\SSS_{N\cdots 21}(\bx;\by)=\prod_{\substack{i,j\geq 1\\i+j\leq N}}(x_i-y_j)\]
and letting $\SSS_{\sigma s_i}(\bx;\by)=\partial_i^{\bx}\SSS_\sigma(\bx;\by)$ whenever $\ell(\sigma s_i)<\ell(\sigma)$. The polynomial $\SSS_\sigma(\bx;\by)$ does not depend on our choice of $N$ when we regard $\sigma$ as an element of $S_\infty=\bigcup_{N\geq 1} S_N$ by appending fixed points. The ordinary \dfn{Schubert polynomials} $\SSS_\sigma(\bx)=\SSS_\sigma(\bx;\zer)$ form a basis for $\ZZ[x_1,x_2,\ldots]$ as a $\ZZ$-module \cite{Man}. We say a polynomial is \dfn{Schubert-positive} if its coefficients in this basis are nonnegative. We have $\SSS_{\eid}=1$.

\subsection{Schubert Positivity}
Given $r\in[n-2]$, let $C_r(w)$ be the set of entries greater than $r+1$ that we encounter when we read $w$ cyclically from $r+1$ to $r$. Let
\begin{equation}\label{eq:eta}
 \eta_w=\prod_{r=1}^{n-2}\prod_{h\in C_r(w)}\prod_{p=1}^r(x_p+v_h)
 \qquad\text{and}\qquad F_w=\frac{\psi_w}{\eta_w}.
\end{equation}
The factor $\eta_w$ is the polynomial $\mathrm{xyFact}(w)$ of Kim and Williams \cite[Definition~1.10]{KW} after the substitution $\by=-\bu$. Indeed, $h\in C_r(w)$ if and only if $h>r+1$ and $r,r+1,h$ appear in this cyclic order in $w$. For example, $C_r(\eid_n)=\{r+2,\ldots,n\}$, so $\eta_{\eid_n}=\psi_{\eid_n}$.

Kim and Williams call a permutation \dfn{evil-avoiding} if it avoids the patterns $2413$, $4132$, $4213$, and $3214$. They proved that whenever $w$ is evil-avoiding and begins with $1$, the quotient $F_w$ is a product of double Schubert polynomials \cite[Theorem~1.11]{KW}. Our main result applies to arbitrary permutations.

\begin{theorem}\label{thm:main}
For every $w\in S_n$, the largest product of jump rates dividing $\psi_w$, counted with multiplicity, is $\eta_w$. Each of the polynomials $F_w$ and $\psi_w$ is a nonnegative integer linear combination of products
\[\SSS_\sigma(\bx)\SSS_\tau(\bu)\]
with $\sigma,\tau\in S_\infty$.
\end{theorem}

Since ordinary Schubert polynomials have nonnegative integer coefficients, \cref{thm:main} implies Cantini's conjecture \cite[Conjecture~2]{Can}.

Let us specialize $\bu$ to $\zer$. Write $\alpha_r(w)=|C_r(w)|$ and $X_r=x_1\cdots x_r$. In this case, \eqref{eq:normalization} and \eqref{eq:eta} become
\[\psi_{\eid_n}(\bx,\zer)=\prod_{p=1}^{n-2}x_p^{\binom{n-p}{2}}\qquad\text{and}\qquad
 \eta_w(\bx,\zer)=\prod_{r=1}^{n-2}X_r^{\alpha_r(w)}.\]
Kim and Williams \cite[Theorem~1.3]{KW} proved that the latter polynomial is the largest monomial dividing $\psi_w(\bx,\zer)$, as conjectured by Lam and Williams. We will use their result to prove the maximality assertion in \cref{thm:main}. Since $\SSS_\tau(\zer)=0$ unless $\tau=\eid$, \cref{thm:main} yields the following strengthening of \cite[Conjecture~1(3)]{LW}.

\begin{corollary}\label[corollary]{cor:lw}
For every $w\in S_n$, both $\psi_w(\bx,\zer)$ and its quotient by its largest monomial factor are Schubert-positive.
\end{corollary}

\begin{remark}\label[remark]{rem:conventions}
The convention in \cite{LW} differs slightly from the one we are using. If $\varphi(\sigma)$ denotes the weight of $\sigma$ in \cite{LW}, then
\[\varphi(\sigma)=\psi_{\rev(\sigma^{-1})}(\bx,\zer),\]
where $\rev$ denotes reversal. The discrete-time transition matrix in \cite{LW} is the identity plus the generator in our convention after this relabeling. 
\end{remark}

\begin{example}\label[example]{ex:13524}
Let $w=13524$ as in \cref{fig:dynamics}. We have $C_1(w)=\{4\}$, $C_2(w)=\{5\}$, and $C_3(w)=\emptyset$, so
\[\eta_w=(x_1+u_2)(x_1+u_1)(x_2+u_1).\]
Writing $\SSS_\tau$ for $\ssb{\tau}$, a direct computation shows that
\begin{equation}\label{eq:example}
 F_{13524}=\SSS_{25431}+\SSS_{51432}+(x_2+u_2)\SSS_{15432}.
\end{equation}
Upon setting $\bu=\zer$, we can use Monk's formula to write
\[x_2\SSS_{15432}(\bx)=\SSS_{164325}(\bx)-\SSS_{51432}(\bx).\]
Thus, the specialization of the last summand in \eqref{eq:example} has a negative Schubert coefficient. The negative term cancels with the second summand, giving
\[\psi_{13524}(\bx,\zer)=x_1^2x_2\left(\SSS_{164325}(\bx)+\SSS_{25431}(\bx)\right)\]
as in \cite[Table~2]{KW}. Note that we have already encountered a permutation of size $6$ in our discussion of the TASEP on a ring with $5$ sites. Kim and Williams \cite[Problem~11.3]{KW} asked for expansions like \eqref{eq:example}, in which $F_w$ is written as a positive sum of double Schubert polynomials multiplied by linear factors of the form $x_p+u_k$. We will not pursue their question here.
\end{example}

\subsection{Spectral Parameters}\label{subsec:spectral}
One might hope to prove \cref{thm:main} by starting with the particularly simple expression \eqref{eq:normalization} and modifying the permutation one pair of adjacent entries at a time. To do this, we will make use of a deformation of the steady state weights introduced by Cantini \cite{Can}. The idea is to associate an additional variable to each site of the ring.

Let $\Psi_w(\bz)$ be the \dfn{deformed steady state weight} of $w$ with spectral parameters $\bz=(z_1,\ldots,z_n)$ as in \cite[Proposition~4.2]{KW}, with $\by=-\bu$. It has degree at most $n-1$ in each $z_c$, and the coefficient of $z_1^{n-1}\cdots z_n^{n-1}$ is $\psi_w$ \cite{Can,KW}. It will be convenient to work with the polynomial
\begin{equation}\label{eq:G}
 G_w(\bt)=\left.\frac{\Psi_w(\bz)}{z_1^{n-1}\cdots z_n^{n-1}}\right|_{z_c=-1/t_c}.
\end{equation}
Here $\bt=(t_1,\ldots,t_n)$, and we make the substitution for every $c\in[n]$. In particular, $G_w(\zer)=\psi_w$. We will sometimes write $G_w(\bx,\bu;\bt)$ to make the dependence on the two alphabets explicit.

When $\bu=\zer$, Ayyer and Linusson \cite{AL} conjectured a formula for $\psi_w$ in terms of multiline queues, which Arita and Mallick \cite{AM} proved. Kim and Williams \cite[Theorem~9.3]{KW} extended this formula to the deformed steady state weights. As we explain in \cref{sec:queues}, the change of variables in \eqref{eq:G} allows us to mark vacancies in a multiline queue. The exponent of $t_c$ records the number of marked vacancies in column $c$.

As usual, we write $[\bt^\gamma]$ for the operator that extracts the coefficient of $t_1^{\gamma_1}\cdots t_n^{\gamma_n}$. The next theorem generalizes \cref{cor:lw}.

\begin{theorem}\label{thm:marks}
Let $w\in S_n$ and $\gamma\in\ZZ_{\geq 0}^n$. The polynomial $[\bt^\gamma]G_w(\bx,\zer;\bt)$ is Schubert-positive in $\bx$, as is its quotient by $\eta_w(\bx,\zer)$.
\end{theorem}

The restriction to one alphabet in \cref{thm:marks} is important. For instance, when $n=3$, we have $[t_1]G_{123}(\bt)=-(u_1+u_2)(x_1+u_1)$.

\section{A Coefficient Formula for the Steady State Weights}\label{sec:formula}

\subsection{Encoding Permutations}
In view of the cyclic symmetry of the TASEP, we may restrict our attention to permutations whose first entry is $1$. Let us recall a way of encoding such permutations from \cite[Section~10]{KW}.

Suppose $r\in[n-2]$ and $w\in S_n$ begins with $12\cdots r$. We can perform a \dfn{move of type $r$} by removing the last entry of $w$ and inserting it immediately after $r$. In other words, a move of type $r$ cyclically shifts the last $n-r$ entries one position to the right.

Starting with $\eid_n$, we perform $m_{n-2}$ moves of type $n-2$, followed by $m_{n-3}$ moves of type $n-3$, and so on, ending with $m_1$ moves of type $1$. We require that $0\leq m_r\leq n-1-r$ for every $r\in[n-2]$. Let $w$ be the resulting permutation. When we are about to perform the moves of type $r$, our permutation begins with $12\cdots(r+1)$. Each move of type $r$ removes an entry $h>r+1$ from the cyclic interval from $r+1$ to $r$. The subsequent moves of smaller types leave the cyclic order of the entries in $\{r,r+1,\ldots,n\}$ unchanged. Thus, $C_r(w)$ consists of precisely the entries in $\{r+2,\ldots,n\}$ that we did not move at this stage. In particular,
\[\alpha_r(w)=n-1-r-m_r.\]
It follows that distinct choices of $(m_1,\ldots,m_{n-2})$ yield distinct permutations. Since there are $(n-1)!$ such choices, we obtain each permutation in $S_n$ beginning with $1$ exactly once.

Write $(r_j,h_j)$ for the type and the moved entry of the $j$-th move, and let $m$ be the total number of moves. If the last move takes $w'$ to $w$ and $(r_m,h_m)=(r,h)$, then
\begin{equation}\label{eq:remove}
 \eta_{w'}=\eta_w\prod_{p=1}^r(x_p+v_h).
\end{equation}
Indeed, the only change in the sets in \eqref{eq:eta} is the removal of $h$ from $C_r(w')$. We will see these same factors in the denominators in the exchange equations.

\subsection{The Coefficient Extraction}
Let $\br=(r_1,\ldots,r_m)$, and let $\mb=(b_1,\ldots,b_m)$, where $b_i=n-1-r_i$. We associate a variable $\zeta_i$ to the $i$-th move. In our coefficient formula, this move contributes a factor $\zeta_j-\zeta_i$ for each of the next $b_i$ moves (or for all of the remaining moves if there are fewer than $b_i$ of them). Thus, it is natural to define
\[I_j=\{i\in[j-1]:j\leq i+b_i\}\qquad\text{and}\qquad d_j=|I_j|\]
for each $j\in[m]$. Let $\bzeta=(\zeta_1,\ldots,\zeta_m)$, and let
\[D(\bzeta)=\prod_{j=1}^m\prod_{i\in I_j}(\zeta_j-\zeta_i)\quad\text{and}\quad
 B(\bx,\bzeta)=\prod_{j=1}^m\prod_{p=1}^{n-1-d_j}(x_p+\zeta_j).\]
We often abbreviate these polynomials by $D$ and $B$, respectively.

For $r\in[n-2]$, define a linear operator $\cR_r$ on polynomials in a variable $z$ by
\begin{equation}\label{eq:res}
 \cR_r f=[z^{-1}]_\infty\,\frac{f(z)}{\prod_{h=r+1}^n(z-v_h)}
 =[z^{n-1-r}]_\infty\, f(z)\prod_{k=1}^{n-r}(1-u_k/z)^{-1}.
\end{equation}
Here we expand at infinity, i.e., in powers of $z^{-1}$, and take the indicated coefficient. Equivalently, $\cR_r z^d$ is the sum of all monomials of degree $d-(n-1-r)$ in $u_1,\ldots,u_{n-r}$, which is $0$ when $d<n-1-r$.
Write $\cR_{\br}$ for the operation of applying $\cR_{r_j}$ in the variable $\zeta_j$ for each $j\in[m]$. These operations commute. We extend them to formal power series in other variables by applying them to each coefficient separately.

\begin{proposition}\label[proposition]{prop:formula}
If $w\in S_n$ begins with $1$, then
\begin{equation}\label{eq:formula}
 F_w=\cR_{\br}\big(D(\bzeta)B(\bx,\bzeta)\big).
\end{equation}
In particular, $F_w$ is a polynomial. When $\bu=\zer$, we have
\[F_w(\bx,\zer)=[\bzeta^{\mb}]\big(D(\bzeta)B(\bx,\bzeta)\big).\]
\end{proposition}

\begin{example}\label[example]{ex:five}
Let us return to the permutation $13524$ from \cref{ex:13524}. We have
\[12345\xrightarrow{3}12354\xrightarrow{2}12435\xrightarrow{1}15243\xrightarrow{1}13524,\]
where the number above each arrow is the type of the corresponding move. Thus, $\br=(3,2,1,1)$, $\mb=(1,2,3,3)$, and $(h_1,h_2,h_3,h_4)=(5,4,5,3)$. We have
\[I_1=\emptyset,\quad I_2=\{1\},\quad I_3=\{2\},\quad I_4=\{2,3\},\]
so $(d_1,d_2,d_3,d_4)=(0,1,1,2)$. To compute $F_{13524}(\bx,\zer)$, we multiply the $16$ entries in \cref{fig:factors} and extract the coefficient of $\zeta_1\zeta_2^2\zeta_3^3\zeta_4^3$. For the two-alphabet formula, we simply multiply the same product by $\prod_{j=1}^4\prod_{k=1}^{b_j+1}(1-u_k/\zeta_j)^{-1}$ before extracting the coefficient.
\end{example}

\begin{figure}[htb]
\centering
\begin{tikzpicture}[x=2.32cm,y=-.60cm]
  \foreach \j/\a in {1/4,2/3,3/3,4/2}{
    \fill[Turquoise!11] (\j-1,0) rectangle (\j,\a);
    \fill[peach!16] (\j-1,\a) rectangle (\j,4);
    \foreach \i in {1,...,\a}{
      \node[DarkGreen] at (\j-.5,\i-.5) {$x_{\i}+\zeta_{\j}$};
    }
  }
  \foreach \j/\i/\row in {2/1/4,3/2/4,4/2/3,4/3/4}{
    \node[orange!65!black] at (\j-.5,\row-.5) {$\zeta_{\j}-\zeta_{\i}$};
  }
  \foreach \i in {0,...,4}{
    \draw[black!35,thin] (0,\i)--(4,\i);
    \draw[black!35,thin] (\i,0)--(\i,4);
  }
  \draw[black!75,semithick] (0,4)--(1,4)--(1,3)--(3,3)--(3,2)--(4,2);
\end{tikzpicture}
\caption{The factors inside the coefficient extraction in \eqref{eq:formula} for the permutation $13524$. The factors in $B(\bx,\bzeta)$ are shown in {\color{DarkGreen}green}, and those in $D(\bzeta)$ are shown in {\color{orange!65!black}orange}. The $j$-th column corresponds to the $j$-th move.}\label{fig:factors}
\end{figure}

\subsection{The Exchange Equations}
In order to prove \cref{prop:formula}, we will prove a more general result involving the spectral parameters from \cref{subsec:spectral}. Let $R$ denote the map that cyclically shifts the entries of a permutation one position to the right. Let
\[P_a(t)=\prod_{p=1}^a(1+x_pt),\qquad Q_h(t)=1-v_ht,\qquad Q_{>i}(t)=\prod_{h=i+1}^n Q_h(t).\]
We let $\partial_i$ denote the divided difference operator acting on $t_i$ and $t_{i+1}$. Cantini's exchange equations \cite[(23), (27), (28), (34)]{Can} and the normalization in \cite[Proposition~4.2]{KW} give the identities
\begin{align}
 G_{\eid_n}(\bt)&=\eta_{\eid_n}\prod_{c=1}^n P_{c-1}(t_c)Q_{>c}(t_c),\label{eq:base}\\
 G_{Rw}(\bt)&=G_w(t_2,\ldots,t_n,t_1),\label{eq:rot}\\
 G_{ws_i}(\bt)&=\frac{Q_h(t_i)(1+x_pt_{i+1})}{x_p+v_h}\,\partial_iG_w(\bt)
 \qquad\text{if }w_i=h>p=w_{i+1}.\label{eq:exchange}
\end{align}
Indeed, \eqref{eq:base} follows by applying \eqref{eq:G} to the formula for $\Psi_{\eid_n}$. To obtain \eqref{eq:exchange}, use the symmetry of $z_1^{n-1}\cdots z_n^{n-1}$ in $z_i,z_{i+1}$ and observe that under the substitution $z_c=-1/t_c$, we have
\[\frac{(z_i+v_h)(z_{i+1}-x_p)}{z_i-z_{i+1}}=\frac{Q_h(t_i)(1+x_pt_{i+1})}{t_i-t_{i+1}}.\]

To see the direction of the rotation in \eqref{eq:rot}, cyclically shift both the word and the site variables one position to the right. This preserves the cyclic system of exchange equations. By \cite[Corollary~7]{Can}, the resulting vector differs from the original one by a symmetric scalar function of the site variables. Applying the simultaneous rotation $n$ times shows that the $n$-th power of this function is $1$. Comparing the coefficients of $z_1^{n-1}\cdots z_n^{n-1}$, which are the cyclically invariant steady state weights, shows that the scalar is $1$. Thus, $G_{Rw}(R\bt)=G_w(\bt)$, as desired.

The reason these identities are particularly convenient for us is that we can perform a move of type $r$ by first applying $R$ and then swapping the new first entry successively with $1,\ldots,r$. For instance, we can perform the second move in \cref{ex:five} via
\[12354\xrightarrow{R}41235\xrightarrow{s_1}14235\xrightarrow{s_2}12435.\]
The larger of the two entries involved in each swap is on the left, so we can use \eqref{eq:exchange} at each step.

For $i\in[m]$ and $c\in[n]$, let
\begin{equation}\label{eq:lengths}
 L_i=\min\{n,r_i+1+m-i\},\qquad q_c=|\{i\in[m]:L_i\geq c\}|,\qquad p_c=c-1-m+q_c.
\end{equation}
One can think of $L_i$ as a length that starts at $r_i+1$ when we perform the $i$-th move and increases by $1$ with each subsequent move until it reaches $n$. Note that $0\leq p_c\leq c-1$ because the integers $r_i+1+m-i$ are positive and strictly decreasing. Finally, let
\[H_L(z)=\prod_{c=1}^L\frac{1}{1-t_cz},\qquad Q_w(t)=\prod_{j=1}^m Q_{h_j}(t),\qquad Q_{w,c}(t)=Q_w(t)\prod_{i=c+1}^n Q_{w_i}(t).\]
We view $H_L(z)$ as a formal power series in $\bt$ with coefficients in $\ZZ[z]$.

\begin{proposition}\label[proposition]{prop:full}
If $w\in S_n$ begins with $1$, then
\begin{equation}\label{eq:spec}
 \frac{G_w(\bt)}{\eta_w}=
 \left(\prod_{c=1}^n P_{p_c}(t_c)Q_{w,c}(t_c)\right)
 \cR_{\br}\left(DB\prod_{j=1}^m H_{L_j}(\zeta_j)\right).
\end{equation}
\end{proposition}

\subsection{Proof of the Coefficient Formula}
We first explain why the operator $\cR_r$ appears when we perform a move of type $r$. If $\bu=\zer$, then applying $\partial_1,\ldots,\partial_r$ in this order to $1/(1-t_1z)$ yields $z^rH_{r+1}(z)$. Comparing coefficients of $z^d$ gives
\[\partial_r\cdots\partial_1 f(t_1)=[z^{n-1-r}]\,z^{n-1} f(1/z) H_{r+1}(z)\]
for $f(t)=t^d$ with $0\leq d\leq n-1$, and hence for every polynomial $f$ of degree at most $n-1$. The next lemma gives the corresponding identity when we retain the second alphabet.

\begin{lemma}\label[lemma]{lem:dd}
Let $f$ be a polynomial of degree at most $n-1$ with coefficients independent of $t_1,\ldots,t_{r+1}$. Then
\begin{equation}\label{eq:dd}
 \frac{\partial_r\cdots\partial_1\left(f(t_1)\prod_{i=1}^r Q_{>i}(t_{i+1})\right)}
 {Q_{>r}(t_{r+1})\prod_{i=1}^r Q_{>i}(t_i)}
 =\cR_r\left(z^{n-1}f(1/z)H_{r+1}(z)\right).
\end{equation}
\end{lemma}
\begin{proof}
For $r=1$, the left-hand side is $\partial_1(f(t_1)/Q_{>1}(t_1))$. Write $f(t)/Q_{>1}(t)=\sum_{d\geq 0}c_dt^d$. Since $\partial_1(t_1^d)=[z^{d-1}]H_2(z)$, this gives $\sum_{d\geq 1}c_d[z^{d-1}]H_2(z)$. On the other hand, $\prod_{h=2}^n(z-v_h)=z^{n-1}Q_{>1}(1/z)$, so the right-hand side is
\[[z^{-1}]_\infty\left(\sum_{d\geq0}c_d z^{-d}\right)H_2(z).\]
The two expressions agree coefficientwise in $t_1,t_2$.

To pass from $r-1$ to $r$, pull the common factor $Q_{>r}(t_r)Q_{>r}(t_{r+1})$ through $\partial_r$. The remaining factor involving $t_r$ in the integrand is $Q_r(t_r)/(1-t_rz)$, since $Q_{>r-1}=Q_rQ_{>r}$. Now
\[\partial_r\left(\frac{1-v_rt_r}{1-t_rz}\right)=\frac{z-v_r}{(1-t_rz)(1-t_{r+1}z)}.\]
The numerator cancels exactly the factor $z-v_r$ in the denominator of $\cR_{r-1}$. This proves \eqref{eq:dd}.
\end{proof}

\begin{proof}[Proof of \cref{prop:full}]
We prove \eqref{eq:spec} by induction on $m$. When $m=0$, \eqref{eq:spec} is \eqref{eq:base}. Suppose the last move has type $r$ and moves the entry $h$. Let $w'$ be the preceding word, and use primes for its data. The sets $I_i$ and the integers $b_i$ for $i\in[m-1]$ are the same for $w$ and $w'$. We first rotate $w'$ to the right and then swap its new first entry $h$ successively with $1,\ldots,r$.

Consider the effect of \eqref{eq:rot} on the induction hypothesis. For $i<m$, we have $L_i=\min(n,L'_i+1)$ and
\begin{equation}\label{eq:active}
 L'_i<n\quad\Longleftrightarrow\quad m-i\leq b_i\quad\Longleftrightarrow\quad i\in I_m.
\end{equation}
Consequently, $H_{L'_i}(\zeta_i)$ becomes $(1-t_1\zeta_i)H_{L_i}(\zeta_i)$ if $i\in I_m$, and it remains $H_n(\zeta_i)$ otherwise. Also, $p'_n=n-1-d_m$. Thus, the $P$-factor at the old last site and the new numerators from the $H$-factors give
\[f(t_1)=P_{n-1-d_m}(t_1)\prod_{i\in I_m}(1-t_1\zeta_i).\]
All the remaining $H$-factors are symmetric in $t_1,\ldots,t_{r+1}$ because each earlier move has type at least $r$.

Let us now examine the $Q$-factors. The old last site contributes $Q_{w'}(t_1)$. Since $w'$ begins with $12\cdots r$, the old site $i$ contributes $Q_{w'}(t_{i+1})Q_{>i}(t_{i+1})$ for $1\leq i\leq r$. The product of the $Q_{w'}$-factors is symmetric in the first $r+1$ variables. After setting these symmetric factors aside, the part of the expression involved in the swaps is
\[f(t_1)\prod_{i=1}^r P_{i-1}(t_{i+1})Q_{>i}(t_{i+1}),\]
since $p'_i=i-1$ for $i\leq r$.

At swap $i$, the outside factors $P_{i-1}(t_i)P_{i-1}(t_{i+1})$ pass through $\partial_i$ by symmetry. This holds initially since $P_0=1$, and the multiplier $1+x_it_{i+1}$ changes the second factor into $P_i(t_{i+1})$, giving the claim for the next swap. The multiplier $Q_h(t_i)$ is untouched by all subsequent swaps. By \eqref{eq:remove}, the product of the denominators in \eqref{eq:exchange} is $\eta_{w'}/\eta_w$.

The polynomial $f$ has degree at most $n-1$. Thus, we may apply \cref{lem:dd} inside the earlier coefficient extractions. The new factor inside the extraction is
\[z^{n-1}f(1/z)H_{r+1}(z)=H_{r+1}(z)\prod_{p=1}^{n-1-d_m}(z+x_p)\prod_{i\in I_m}(z-\zeta_i).\]
These are precisely the factors involving $\zeta_m$ in \eqref{eq:spec} since $L_m=r+1$. The extractions commute because the coefficient of each monomial in $\bt$ is a polynomial in $\bzeta$ before applying the operators.

To check the outside factors, we have $p_c=c-1$ for $c\leq r+1$ and $p_c=p'_{c-1}$ for $c>r+1$. For the other alphabet, the required identities are
\[
 Q_{w,c}(t)=
 \begin{cases}
 Q_{w'}(t)Q_h(t)Q_{>c}(t)&\text{if }c\leq r,\\
 Q_{w'}(t)Q_{>r}(t)&\text{if }c=r+1,\\
 Q_{w',c-1}(t)&\text{if }c>r+1.
 \end{cases}
\]
Indeed, $Q_w=Q_{w'}Q_h$, and for $c\geq r+1$ the old suffix after $c-1$ loses exactly the entry $h$. These are exactly the factors produced by \eqref{eq:dd}, the symmetric factors we set aside, and the multipliers $Q_h(t_i)$. This completes the induction.
\end{proof}

\begin{proof}[Proof of \cref{prop:formula} and the maximality assertion in \cref{thm:main}]
Setting $\bt=\zer$ in \cref{prop:full} gives \eqref{eq:formula}. The right-hand side is a polynomial by \eqref{eq:res}. Setting $\bu=\zer$ turns each $\cR_{r_j}$ into the operator $[\zeta_j^{b_j}]$.

Suppose some jump rate $x_p+u_k$ divides $F_w$. Then $x_p$ divides $F_w(\bx,\zer)$. This contradicts the result of Kim and Williams \cite[Theorem~1.3]{KW} that $\eta_w(\bx,\zer)$ is the largest monomial dividing $\psi_w(\bx,\zer)$. Thus, $\eta_w$ accounts for all of the jump rates dividing $\psi_w$, including their multiplicities.
\end{proof}

\section{A Tower of Projective Bundles}\label{sec:tower}

We now explain how the factors $\zeta_j-\zeta_i$ in \eqref{eq:formula} arise when we integrate over a certain variety of flags. An important observation is that, for each $j$, the indices $i$ for which $\zeta_j-\zeta_i$ appears form an interval ending at $j-1$.

The construction works for any weakly increasing sequence $\mb=(b_1,\ldots,b_m)$ of nonnegative integers with $b_j<n-1$. We do not need to assume that $\mb$ arises from a permutation. We take $r_j=n-1-b_j$ and use \eqref{eq:res} also for $r=n-1$. As in \cref{sec:formula}, let $I_j=\{i\in[j-1]:j\leq i+b_i\}$ and $d_j=|I_j|$. Since $1+b_1,\ldots,m+b_m$ are strictly increasing, we have
\begin{equation}\label{eq:interval}
 I_j=\{\lambda_j+1,\ldots,j-1\},\qquad\text{where}\qquad \lambda_j=j-1-d_j.
\end{equation}
More explicitly, $\lambda_j$ is the number of indices $i$ such that $i+b_i<j$. It follows that $\lambda_{j+1}-\lambda_j\in\{0,1\}$, so both $(\lambda_1,\ldots,\lambda_m)$ and $(d_1,\ldots,d_m)$ are weakly increasing. Also, if $i\in I_j$, then $j-i\leq b_i\leq b_j$, so $d_j\leq b_j$.

\subsection{Constructing the Variety}
We work over $\CC$. Let us first describe the idea behind the construction. Suppose we want to build a flag $W_1\subset\cdots\subset W_m$ by choosing the subspaces one at a time. At step $j$, we need to choose a line in the quotient of some ambient space by $W_{j-1}$. If the ambient space is fixed, then all of the indices $1,\ldots,j-1$ will contribute factors $\zeta_j-\zeta_i$ in the projective bundle formula. We would like to cancel the contributions from the first $\lambda_j$ indices. To do this, we will allow the ambient space at step $j$ to depend on our previous choices by including a copy of $W_{\lambda_j}$ in it.

Let $E$ be a complex vector space of dimension $n-1$ with a complete flag \[0=E_0\subset E_1\subset\cdots\subset E_{n-1}=E,\] where $\dim E_i=i$. Set
\[V=E\otimes_{\CC}\CC[z]/(z^m),\]
and let $T\colon V\to V$ be multiplication by $z$. In other words, we write $V=E\oplus zE\oplus\cdots\oplus z^{m-1}E$, and $T$ shifts each summand to the next and annihilates the last summand.

Let $Y=Y(\mb)$ be the variety of flags $0=W_0\subset W_1\subset\cdots\subset W_m\subseteq V$ such that $\dim W_j=j$ and
\begin{equation}\label{eq:spaces}
 W_j\subseteq\cB_j=E_{b_j+1}\oplus TW_{\lambda_j}
\end{equation}
for all $j\in[m]$. When $m=0$, there is only one such flag.

\begin{figure}[!htb]
\centering
\begin{tikzpicture}[
  inclusion/.style={-{Stealth[length=2mm,width=1.45mm]},line width=.53pt,black!80},
  every node/.style={inner sep=3pt}]
  \colorlet{shifted}{Turquoise!65!black}
  \node (B1) at (0,0) {$E_2$};
  \node (B2) at (2.55,0) {$E_3$};
  \node (B3) at (5.55,0) {$E_4\oplus{\color{shifted}TW_1}$};
  \node (B4) at (9.05,0) {$E_4\oplus{\color{shifted}TW_1}$};
  \draw[inclusion] (B1) -- (B2);
  \draw[inclusion] (B2) -- (B3);
  \node at (7.30,0) {$=$};
  \foreach \j/\x/\d in {1/0/1,2/2.55/1,3/5.55/2,4/9.05/1}{
    \node (W\j) at (\x,-1.18) {$W_{\j}$};
    \draw[inclusion] (W\j) -- (B\j);
    \node at (\x,-2.03) {$\mathbb P^{\d}$};
  }
  \foreach \j/\k in {1/2,2/3,3/4}{\draw[inclusion] (W\j) -- (W\k);}
  \draw[shifted,line width=.85pt,-{Stealth[length=2.2mm]}]
    (W1.west) .. controls (-1.30,-1.18) and (-1.51,.84) .. (1.05,.84)
    -- node[above] {$T$} (4.37,.84)
    .. controls (5.30,.84) and (6.02,.80) .. (6.02,.30);
  \draw[black!22,thin] (-.68,-1.61) -- (10.02,-1.61);
\end{tikzpicture}
\caption{The flag in \cref{ex:flag}. The straight arrows are inclusions. The bottom row gives the projective space parametrizing each successive choice.}\label{fig:tower}
\end{figure}
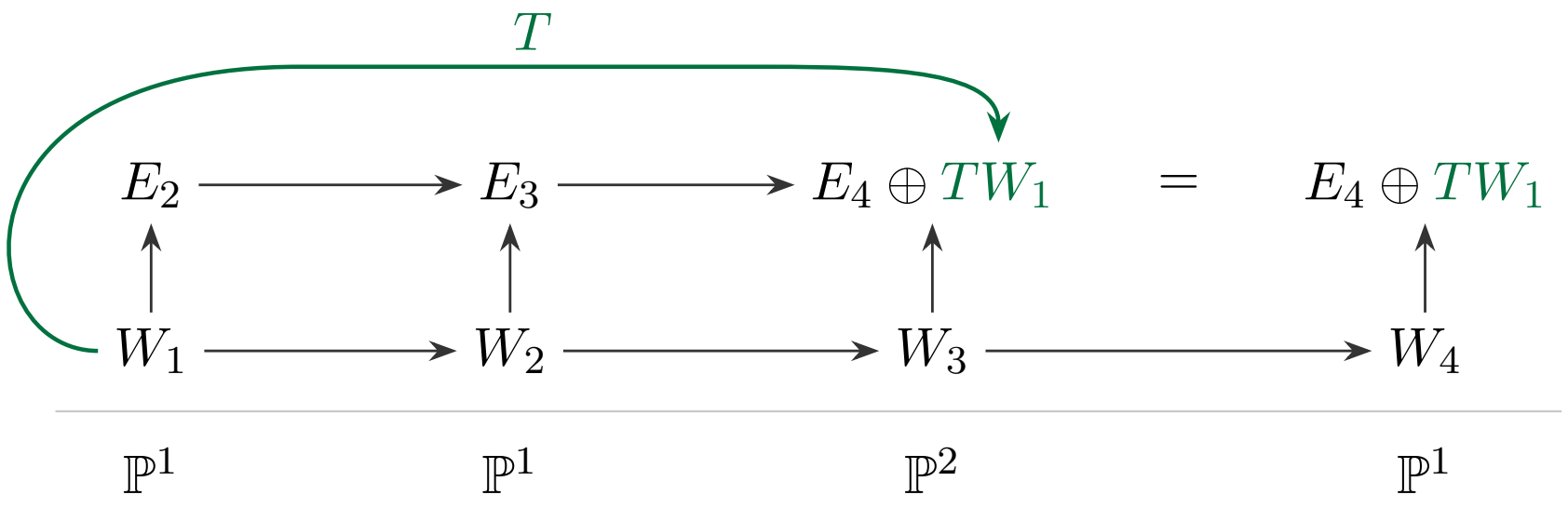

\begin{example}\label[example]{ex:flag}
Let us return to the permutation $13524$ from \cref{ex:five}. We have $\mb=(1,2,3,3)$ and $(\lambda_1,\lambda_2,\lambda_3,\lambda_4)=(0,0,1,1)$. As shown in \cref{fig:tower}, we first choose a line $W_1$ in $E_2$ and then a plane $W_2$ in $E_3$ containing $W_1$. Our first choice determines the ambient space $E_4\oplus TW_1$ for both remaining steps. For instance, to choose $W_3$, we choose a line in the $3$-dimensional space $(E_4\oplus TW_1)/W_2$.
\end{example}

The same construction makes sense when $E$ is a vector bundle of rank $n-1$ on a smooth base $S$ and $E_\bullet$ is a complete flag of subbundles of $E$. We obtain a variety $Y$ with a projection $\pi\colon Y\to S$ by making the above choices in each fiber. In particular, if $m=0$, then $\pi$ is the identity on $S$. The point of allowing the flag $E_\bullet$ to vary will be to account for the alphabet $\bu$.

\subsection{Integrating over the Tower}
We work with integral Chow groups. For a vector bundle $\cF$, we write $c_i(\cF)$ for its $i$-th Chern class and $c(\cF;t)=\sum_{i\geq 0}c_i(\cF)t^i$ for its Chern polynomial. We now recall a few standard notions \cite[Sections~3.1 and~3.2]{Ful}. Let $\cE$ be a vector bundle of rank $e$ on a variety $S$. The \dfn{projective bundle of lines} in $\cE$ is the variety $\mathbb{P}(\cE)$ whose points are the pairs $(p,\ell)$ such that $p\in S$ and $\ell$ is a line in the fiber of $\cE$ over $p$. The map $\pi\colon\mathbb{P}(\cE)\to S$ that sends $(p,\ell)$ to $p$ has fibers isomorphic to the projective space $\mathbb{P}^{e-1}$. The \dfn{tautological line bundle} on $\mathbb{P}(\cE)$ is the line bundle whose fiber over $(p,\ell)$ is the line $\ell$ itself. If $\zeta$ is the first Chern class of the dual of the tautological line bundle, then the \dfn{projective bundle formula} states that
\[\pi_*(\zeta^k\,\pi^*\xi)=0\quad\text{for }0\leq k<e-1\qquad\text{and}\qquad\pi_*(\zeta^{e-1+q}\,\pi^*\xi)=\left([t^q]\frac{1}{c(\cE;t)}\right)\xi\]
for every class $\xi$ on $S$ and every nonnegative integer $q$. A \dfn{tower of projective bundles} is a composition $Y_m\to Y_{m-1}\to\cdots\to Y_0$ of maps such that each $Y_j$ is the projective bundle of lines in a vector bundle on $Y_{j-1}$.

We use the same symbol $W_j$ for the $j$-dimensional subspace in a flag and the corresponding tautological bundle, whose fiber over a flag is the subspace $W_j$ of that flag. Let $\cL_j=W_j/W_{j-1}$. We interpret the variables $u_k$ and $\zeta_j$ as the classes
\[u_k=c_1((E_k/E_{k-1})^*)\qquad\text{and}\qquad \zeta_j=c_1(\cL_j^*).\]
We implicitly pull back bundles and classes along the projections in the tower.

\begin{lemma}\label[lemma]{lem:tower}
The map $\pi\colon Y\to S$ is a tower of projective bundles with successive fiber dimensions $f_j=b_j-d_j$ for $j\in[m]$. For every polynomial $g$ in $\bzeta$ with coefficients in the Chow ring of $S$, we have
\begin{equation}\label{eq:integral}
 \pi_*g(\bzeta)=\cR_{\br}\big(D(\bzeta)g(\bzeta)\big).
\end{equation}
\end{lemma}

\begin{proof}
Let $Y_j$ parametrize the flags obtained by making the first $j$ choices in \eqref{eq:spaces}, so $Y_0=S$ and $Y_m=Y$. Let $\pi_j\colon Y_j\to Y_{j-1}$ forget $W_j$. We have $\pi=\pi_1\circ\cdots\circ\pi_m$.

It follows by induction from \eqref{eq:spaces} and the inequality $\lambda_i<i$ that $W_i\subseteq E\oplus zE\oplus\cdots\oplus z^{i-1}E$. In particular, $T$ is injective on $W_{\lambda_j}$ since $\lambda_j\leq m-1$. Thus, we have a vector bundle
\[\cB_j=E_{b_j+1}\oplus TW_{\lambda_j}\]
of rank $b_j+1+\lambda_j$ on $Y_{j-1}$, where we have pulled back $E_{b_j+1}$ from $S$. Since $b_1,\ldots,b_m$ and $\lambda_1,\ldots,\lambda_m$ are weakly increasing, we have $\cB_{j-1}\subseteq\cB_j$ for $j\geq 2$, where we have implicitly pulled back $\cB_{j-1}$ to $Y_{j-1}$. Applying \eqref{eq:spaces} with $j-1$ in place of $j$, we find that $W_{j-1}\subseteq\cB_{j-1}\subseteq\cB_j$ when $j\geq 2$. Since $W_0=0$, we have $W_{j-1}\subseteq\cB_j$ for all $j\in[m]$.

Choosing $W_j$ now amounts to choosing a line in the vector bundle $\cE_j=\cB_j/W_{j-1}$, which has rank
\[b_j+1+\lambda_j-(j-1)=b_j+1-d_j\geq 1.\]
Indeed, by \eqref{eq:spaces}, the possible choices of $W_j$ are the $j$-dimensional subspaces satisfying $W_{j-1}\subset W_j\subseteq\cB_j$, and the map $W_j\mapsto W_j/W_{j-1}$ is a bijection from these subspaces to the lines in $\cB_j/W_{j-1}$.
Hence, $Y_j$ is the projective bundle of lines in $\cE_j$, and $\cL_j$ is the tautological line bundle on this projective bundle. This proves the first assertion.

Let us see what we accomplished by including $TW_{\lambda_j}$ in $\cB_j$. Since $TW_{\lambda_j}$ is isomorphic to $W_{\lambda_j}$, we have
\begin{equation}\label{eq:cancel}
 \frac{1}{c(\cE_j;t)}
 =\frac{c(W_{j-1};t)}{c(W_{\lambda_j};t)c(E_{b_j+1};t)}
 =\frac{\prod_{i\in I_j}(1-t\zeta_i)}{\prod_{k=1}^{b_j+1}(1-tu_k)}.
\end{equation}
For example, the summand $TW_1$ in the last two columns of \cref{fig:tower} cancels the factor $1-t\zeta_1$ at each of the last two steps. This explains why neither $\zeta_3-\zeta_1$ nor $\zeta_4-\zeta_1$ appears in \cref{fig:factors}.

Since $\zeta_j$ is the first Chern class of the dual of the tautological line bundle on $Y_j=\mathbb P(\cE_j)$, the projective bundle formula gives
\[
 (\pi_j)_*(\zeta_j^a)=[t^{a-f_j}]\frac{1}{c(\cE_j;t)}
 =\cR_{r_j}\left(\zeta_j^a\prod_{i\in I_j}(\zeta_j-\zeta_i)\right),
\]
where we interpret a coefficient with negative index in the power series in $t$ as $0$. For the second equality, substitute $t=1/\zeta_j$ in the last expression in \eqref{eq:cancel} and use $f_j=b_j-d_j$ and $b_j=n-1-r_j$ in \eqref{eq:res}. Applying these identities in the order $m,m-1,\ldots,1$ proves \eqref{eq:integral}.
\end{proof}

\subsection{Effective Classes}
We have now seen how to account for the factors in $D(\bzeta)$. In order to make use of the remaining factors in \eqref{eq:formula}, we recall a few facts from intersection theory and Schubert calculus \cite{Br,Ful,Man}.

A class in the Chow group of a variety is \dfn{effective} if it can be represented by a nonnegative integer linear combination of classes of subvarieties. In particular, the zero class is effective. A vector bundle is \dfn{globally generated} if its global sections span every fiber. We write $\ctop(\cF)$ for the top Chern class of a vector bundle $\cF$. 

The next lemma is a standard fact. 

\begin{lemma}[{\cite[Example~12.1.7(a)]{Ful}}]\label[lemma]{lem:effect}
Let $\cF$ be a globally generated vector bundle on a smooth projective variety $X$. If $\xi$ is an effective class on $X$, then $c_j(\cF)\xi$ is effective for all $j\geq 0$.
\end{lemma}

Let $F_N=\Fl(\CC^N)$ be the variety of complete flags $0=U_0\subset U_1\subset\cdots\subset U_N=\CC^N$, where $\dim U_p=p$. As before, we use $U_p$ to denote the corresponding tautological bundle. If we interpret $x_p$ as $c_1((U_p/U_{p-1})^*)$, then the Schubert polynomials $\SSS_\sigma(\bx)$ for $\sigma\in S_N$ represent the Schubert classes in the Chow ring $A^*(F_N)$. Every effective class on $F_N$ is a nonnegative integer linear combination of Schubert classes. Indeed, its coefficients in the Schubert basis are intersection numbers obtained by intersecting a representative effective cycle with general translates of the dual Schubert varieties.

We will want to deduce an identity of polynomials from an identity of classes on $F_N$. To see why we can do so, recall that the monomials $x_1^{e_1}\cdots x_N^{e_N}$ with $0\leq e_i\leq N-i$ for all $i\in[N]$ map to a $\ZZ$-basis of $A^*(F_N)$. This follows by building a complete flag one subspace at a time and applying the projective bundle formula at each step. The Schubert polynomials indexed by elements of $S_N$ belong to the $\ZZ$-span of these monomials. If $f\in\ZZ[x_1,\ldots,x_{n-1}]$ has degree at most $N-n$, then $f$ also belongs to this span. Thus, if such an $f$ represents an effective class on $F_N$, then $f$ is Schubert-positive as a polynomial.

The same argument works for $F_N\times F_N$ with the two families of Chern roots denoted by $\bx$ and $\bu$. The products $\SSS_\sigma(\bx)\SSS_\tau(\bu)$ for $\sigma,\tau\in S_N$ represent the product Schubert basis. Intersecting with general translates of products of dual Schubert varieties shows that every effective class has nonnegative coefficients in this basis. Again, the equality of classes lifts to an equality of polynomials when $N$ is large enough.

\subsection{Varying Both Flags}\label{subsec:flags}
Let us return to our permutation $w$ with first entry $1$ and the associated sequences $\br$ and $\mb$ from \cref{sec:formula}. Choose $N\geq n+\binom n3$, and let $S=F_N\times F_N$. Write $U_\bullet$ and $E_\bullet$ for the two tautological flags. We use the first $n-1$ steps of each flag, and we write $X=U_{n-1}$ and $E=E_{n-1}$. Form the tower $\pi\colon Y\to S$ associated with $E_\bullet$ as above. By \cref{prop:formula,lem:tower}, we have
\begin{equation}\label{eq:push}
 F_w=\pi_* B(\bx,\bzeta)=\pi_*\left(\prod_{j=1}^m\prod_{p=1}^{n-1-d_j}(x_p+\zeta_j)\right).
\end{equation}
We would like to realize the class $B(\bx,\bzeta)$ in \eqref{eq:push} as the top Chern class of a globally generated vector bundle. To do so, we will use the fact that $d_j$ is weakly increasing in $j$.

Let $\cA_0=0$, and for $j\in[m]$, let
\[\cA_j=\sum_{i=1}^j U_{n-1-d_i}\otimes W_i\subseteq X\otimes V.\]
Observe that
\[\cA_{j-1}\cap (U_{n-1-d_j}\otimes W_j)=U_{n-1-d_j}\otimes W_{j-1}.\]
Indeed, the left-hand side is contained in the right-hand side because $\cA_{j-1}\subseteq X\otimes W_{j-1}$. The reverse containment follows from the fact that $U_{n-1-d_j}\subseteq U_{n-1-d_{j-1}}$ when $j\geq 2$ and is immediate when $j=1$. Thus, the spaces $\cA_j$ have constant rank and form subbundles of $X\otimes V$. Moreover,
\[\cA_j/\cA_{j-1}\cong U_{n-1-d_j}\otimes(W_j/W_{j-1})=U_{n-1-d_j}\otimes\cL_j.\]
It follows that
\[\ctop(\cA_m^*)=\prod_{j=1}^m\ctop(U_{n-1-d_j}^*\otimes\cL_j^*)=\prod_{j=1}^m\prod_{p=1}^{n-1-d_j}(x_p+\zeta_j)=B(\bx,\bzeta).\]

Write $\cA=\cA_m$. Both $X$ and $E$ are subbundles of trivial bundles. Thus, $\cA$ is a subbundle of the trivial bundle with fiber $\CC^N\otimes\big(\CC^N\otimes\CC[z]/(z^m)\big)$. Its dual is globally generated, and
\begin{equation}\label{eq:answer}
 F_w=\pi_*\ctop(\cA^*).
\end{equation}

We also want to realize $\eta_w$ as a product of Chern classes. Let us first describe the shape of the set of factors that occur in $\eta_w$.

\begin{lemma}\label[lemma]{lem:eta}
Write $\eta_w=\prod_{p,k=1}^{n-1}(x_p+u_k)^{e_{pk}}$. Then $e_{pk}$ is weakly decreasing in each index separately.
\end{lemma}
\begin{proof}
The assertion for $p$ is immediate from \eqref{eq:eta}. Let $\wbar$ be obtained from $w$ by reversing the order of its entries and replacing each $i$ by $n+1-i$. An allowed swap of $p$ and $h$ becomes a swap of $n+1-h$ and $n+1-p$. Thus, reversing and complementing interchanges the roles of the two alphabets in the dynamics. Since it also preserves the normalization in \eqref{eq:normalization}, we have $\psi_{\wbar}(\bu,\bx)=\psi_w(\bx,\bu)$. By the maximality assertion in \cref{thm:main}, which we proved in \cref{sec:formula}, we have $\eta_{\wbar}(\bu,\bx)=\eta_w(\bx,\bu)$. The result follows.
\end{proof}

\begin{proof}[Proof of \cref{thm:main}]
The class in \eqref{eq:answer} is effective by \cref{lem:effect} and properness of $\pi$. Since $(n-1-d_j)+d_j-b_j=r_j$, \eqref{eq:formula} shows that $F_w$ is homogeneous of degree $\sum_{j=1}^m r_j$. This is at most $\binom n3$, so our choice of $N$ guarantees the desired positivity for $F_w$ as a polynomial.

By \cref{lem:eta}, each nonempty set of the form $\{(p,k):e_{pk}\geq l\}$ with $l\geq 1$ is a Young diagram. Given one such diagram with row lengths $\rho_1\geq\cdots\geq\rho_{n-1}\geq0$, form the bundle
\begin{equation}\label{eq:diagram}
 \cD_\rho=\sum_{p=1}^{n-1} U_p\otimes E_{\rho_p}\subseteq X\otimes E.
\end{equation}
Adding the rows in order gives successive quotients $(U_p/U_{p-1})\otimes E_{\rho_p}$. Consequently, $\ctop(\cD_\rho^*)=\prod_{p=1}^{n-1}\prod_{k=1}^{\rho_p}(x_p+u_k)$. Taking the product over the diagrams, with repetitions, gives $\eta_w$. Since each $\cD_\rho^*$ is globally generated, repeated application of \cref{lem:effect} shows that $\eta_wF_w=\psi_w$ also represents an effective class. This completes the proof.
\end{proof}

In fact, each of these diagrams fits inside the staircase with row lengths $n-1,n-2,\ldots,1$ since only pairs $(p,k)$ with $p+k\leq n$ occur. The product over such a diagram is the double Schubert polynomial $\ssb{\sigma}$ for the dominant permutation $\sigma$ with Lehmer code $\rho$ \cite{KM,Man}. Here the $p$-th entry of the code is the number of entries to the right of $\sigma_p$ that are smaller than $\sigma_p$, and a permutation is \dfn{dominant} if its code is weakly decreasing. Thus, $\eta_w$ itself is a product of double Schubert polynomials.

\begin{remark}\label[remark]{rem:coefficients}
We can now interpret the coefficients in \cref{thm:main} geometrically. Fix $\sigma,\tau\in S_N$ with $\ell(\sigma)+\ell(\tau)=\sum_{j=1}^m r_j$. Let $Z_\sigma,Z_\tau\subseteq F_N$ be Schubert varieties whose classes are dual to the classes indexed by $\sigma,\tau$, respectively. For a general bilinear form
\[\beta\colon\CC^N\times\big(\CC^N\otimes\CC[z]/(z^m)\big)\to\CC,\]
the coefficient of $\SSS_\sigma(\bx)\SSS_\tau(\bu)$ in $F_w$ counts, with multiplicity, the triples of flags $(U_\bullet,E_\bullet,W_\bullet)$ in $\pi^{-1}(Z_\sigma\times Z_\tau)$ such that
$\beta(U_{n-1-d_j},W_j)=0$ for all $j\in[m]$. Indeed, the bilinear forms generate $\cA^*$, and $\ell(\sigma)+\ell(\tau)+\sum_j f_j=\rank\cA$. Thus, the assertion follows from \eqref{eq:answer} and the projection formula. For the one-alphabet specialization, take $\tau=\eid$, so $Z_\tau$ is a point and the second flag is fixed.
\end{remark}

\begin{example}\label[example]{ex:coefficient}
Let us compute the coefficients of the products $\SSS_{13452}(\bx)\SSS_\tau(\bu)$ in $F_{13524}$. We can extract them from \eqref{eq:example} by applying $\partial^{\bx}_4$, $\partial^{\bx}_3$, and $\partial^{\bx}_2$ in this order and then setting $\bx=\zer$. Indeed, $13452=s_2s_3s_4$, so among the ordinary Schubert polynomials in $\bx$, this operation sends $\SSS_{13452}(\bx)$ to $1$ and all the others to $0$.

Writing $\SSS_\tau=\ssb{\tau}$ as in \cref{ex:13524}, the first two divided differences give
\[\partial^{\bx}_3\partial^{\bx}_4 F_{13524}=\SSS_{25143}+\SSS_{51243}+(x_2+u_2)\SSS_{15243}.\]
Applying $\partial^{\bx}_2$ gives $\SSS_{21543}+\SSS_{15243}+(x_3+u_2)\SSS_{12543}$. Since $\SSS_\tau(\zer;-\bu)=\SSS_{\tau^{-1}}(\bu)$ \cite{Man}, setting $\bx=\zer$ yields
\begin{align*}
&\SSS_{21543}(\bu)+\SSS_{13542}(\bu)+u_2\SSS_{12543}(\bu)\\
&\qquad=2\SSS_{13542}(\bu)+\SSS_{14523}(\bu)+\SSS_{15243}(\bu),
\end{align*}
where the equality follows from Monk's formula. For instance, the product $\SSS_{13452}(\bx)\SSS_{13542}(\bu)$ appears in $F_{13524}$ with coefficient~$2$.
\end{example}

\subsection{The Deformed Steady State Weights}\label{subsec:deformed}
We now return to the deformed steady state weights and prove \cref{thm:marks}. When we set $\bt=\zer$ in \eqref{eq:spec}, only the factors $D$ and $B$ remain inside the coefficient extraction. We have seen how to account for these factors using the tower $Y$ and the bundle $\cA$. When $\bu=\zer$, the remaining factors in \eqref{eq:spec} are Chern polynomials of natural vector bundles on our tower.

\begin{proof}[Proof of \cref{thm:marks}]
In view of \eqref{eq:rot}, we may assume that the first entry of $w$ is $1$. Set $\bu=\zer$. Then each factor $Q_{w,c}(t_c)$ in \eqref{eq:spec} is equal to $1$, and each operator $\cR_{r_j}$ becomes the coefficient extraction $[\zeta_j^{b_j}]$. Let $E$ be a fixed vector space of dimension $n-1$ with a fixed complete flag, so that $V$ is also a fixed vector space. Form the tower $\pi\colon Y\to F_N$ and the bundle $\cA$ as in \cref{subsec:flags}, but with only the first flag varying. Since $E$ is now a trivial bundle with a fixed flag, the classes $u_k$ are $0$.

Recall the integers $q_c$ and $p_c$ from \eqref{eq:lengths}. Since $L_1,\ldots,L_m$ are weakly decreasing, the indices $i$ for which $L_i\geq c$ are precisely $1,\ldots,q_c$. Consequently,
\[
\prod_{i=1}^m H_{L_i}(\zeta_i)
=\prod_{c=1}^n\prod_{i=1}^{q_c}\frac{1}{1-t_c\zeta_i}
=\prod_{c=1}^n\frac{1}{c(W_{q_c};t_c)}
=\prod_{c=1}^n c(V/W_{q_c};t_c),
\]
where the last equality holds because $V$ is a trivial bundle. Moreover, $P_{p_c}(t_c)=c(U_{p_c}^*;t_c)$. Applying \cref{lem:tower} to each coefficient in \cref{prop:full}, we obtain
\[\frac{G_w(\bx,\zer;\bt)}{\eta_w(\bx,\zer)}=\pi_*\left(\ctop(\cA^*)\prod_{c=1}^n c(U_{p_c}^*;t_c)\,c(V/W_{q_c};t_c)\right).\]
Each of the bundles $\cA^*$, $U_{p_c}^*$, and $V/W_{q_c}$ is a quotient of a trivial bundle. Thus, \cref{lem:effect} and properness of $\pi$ imply that the coefficient of $\bt^\gamma$ on the right-hand side represents an effective class. By \eqref{eq:spec}, this coefficient is homogeneous of degree $\sum_{j=1}^m r_j+\sum_{c=1}^n\gamma_c$ in $\bx$ if it is nonzero. Choosing $N$ to be at least $n$ plus this degree, we find that $[\bt^\gamma]G_w(\bx,\zer;\bt)/\eta_w(\bx,\zer)$ is Schubert-positive.

Finally, $\eta_w(\bx,\zer)=\prod_{r=1}^{n-2}X_r^{\alpha_r(w)}$, and $X_r$ is the Schubert polynomial indexed by $23\cdots(r+1)1$. Since the product of two Schubert polynomials is Schubert-positive, multiplying by $\eta_w(\bx,\zer)$ preserves Schubert positivity.
\end{proof}

\section{Marked Vacancies}\label{sec:marks}

\subsection{Multiline Queues}\label{sec:queues}
For the remainder of this section, we set $\bu=\zer$. We recall the multiline queues of Ferrari and Martin \cite{FM} in the case of permutations, using the conventions of Kim and Williams \cite[Sections~8 and~9]{KW}.

A \dfn{multiline queue} $Q$ is an $(n-1)\times n$ array with $r$ balls in row $r$ for each $r\in[n-1]$. The remaining positions are called \dfn{vacancies}. We number the rows from top to bottom and the columns from right to left. To label the balls, first give the unique ball in row $1$ the label $1$. Once we have labeled row $r-1$, consider its balls in increasing order of their labels. Starting directly below each such ball, move to the right in row $r$, wrapping around if necessary, until reaching the first unlabeled ball. Give this ball the same label as the ball we started from. Give the one remaining unlabeled ball in row $r$ the label $r$. The \dfn{type} of $Q$ is the permutation we obtain by reading the bottom row from right to left, interpreting the unique vacancy as $n$. Let $\mlq(w)$ denote the set of multiline queues of type $w$.

For a vacancy $b$ in row $r$ and column $c$, write $r(b)=r$ and $c(b)=c$. Let $i(b)$ be the smallest label of a ball whose search in row $r$ traverses $b$, with $i(b)=r$ if there is no such ball. Recall that $X_r=x_1\cdots x_r$. The weight of $Q$ from \cite[Definition~8.2]{KW} is
\[\wt(Q)=\prod_{b}\frac{X_{r(b)}}{x_{i(b)}},\]
where the product is over the vacancies of $Q$. Indeed, an untraversed vacancy in row $r$ contributes $X_{r-1}$, and for a traversed vacancy we multiply this by $x_r/x_{i(b)}$.

After the substitution in \eqref{eq:G}, the formula in \cite[Definition~9.1 and Theorem~9.3]{KW} becomes
\begin{equation}\label{eq:mlq}
 G_w(\bx,\zer;\bt)=\sum_{Q\in\mlq(w)}\wt(Q)\prod_b(1+t_{c(b)}x_{i(b)}).
\end{equation}
Choosing the term $t_{c(b)}x_{i(b)}$ amounts to marking $b$. Thus, \cref{thm:marks} gives Schubert positivity even if we prescribe the number of marks in each column and divide the resulting generating function by $\eta_w(\bx,\zer)$.

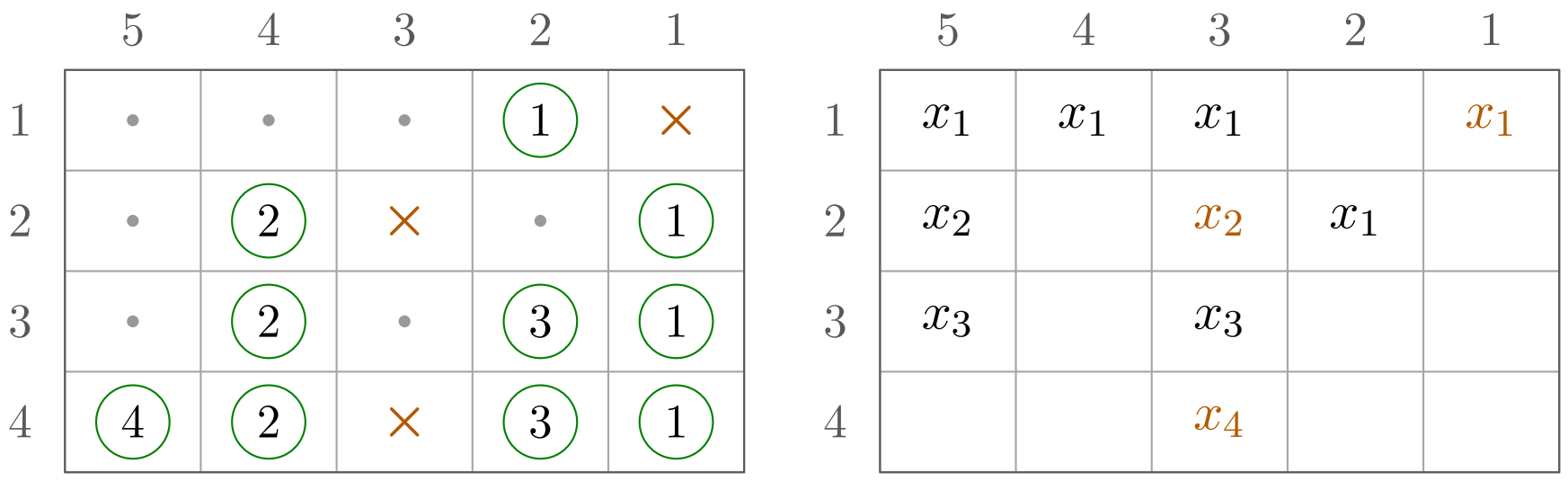
\begin{figure}[htb]
\centering
\begin{tikzpicture}[x=1.00cm,y=-.74cm]
 \foreach \offset in {0,6.0}{
   \begin{scope}[shift={(\offset,0)}]
          \foreach \j/\i in {0/5,1/4,2/3,3/2,4/1}{
       \node[black!65,font=\small] at (\j+.5,-.4) {$\i$};
     }
     \foreach \i in {1,...,4}{
       \node[black!65,font=\small] at (-.33,\i-.5) {$\i$};
     }
     \foreach \i in {0,...,5}{\draw[black!35,thin] (\i,0)--(\i,4);}
     \foreach \i in {0,...,4}{\draw[black!35,thin] (0,\i)--(5,\i);}
     \draw[black!65] (0,0) rectangle (5,4);
   \end{scope}
 }
 \foreach \r/\c/\i in {1/2/1,2/4/2,2/1/1,3/4/2,3/2/3,3/1/1,4/5/4,4/4/2,4/2/3,4/1/1}{
   \node[circle,draw=DarkGreen,fill=white,inner sep=0pt,minimum size=5.4mm,font=\small] at (5.5-\c,\r-.5) {$\i$};
 }
 \foreach \r/\c/\i in {1/5/1,1/4/1,1/3/1,2/5/2,2/2/1,3/5/3,3/3/3}{
   \fill[black!40] (5.5-\c,\r-.5) circle (1.25pt);
   \node at (11.5-\c,\r-.5) {$x_{\i}$};
 }
 \foreach \r/\c/\i in {1/1/1,2/3/2,4/3/4}{
   \node[orange!70!black] at (5.5-\c,\r-.5) {$\boldsymbol{\times}$};
   \node[orange!70!black] at (11.5-\c,\r-.5) {$x_{\i}$};
 }
\end{tikzpicture}
\caption{On the left is a multiline queue of type $13524$ with three marked vacancies, indicated by {\color{orange!70!black}$\boldsymbol{\times}$}. On the right are the variables $x_{i(b)}$ assigned to the vacancies.}\label{fig:queue}
\end{figure}

\begin{example}\label[example]{ex:queue}
Consider the multiline queue of type $13524$ in \cref{fig:queue}. The ball in the first row is in column $2$. Its search traverses the vacancy in column $2$ of the second row before reaching the ball in column $1$. Thus, this vacancy is assigned $x_1$. The unmarked weight of the queue is $x_1^5x_2^4x_3$. Marking the three indicated vacancies contributes an additional factor $t_1t_3^2x_1x_2x_4$.
\end{example}

\subsection{The Stoned Inhomogeneous TASEP}\label{subsec:stoned}
The polynomials $G_w(\bx,\zer;\bt)$ also describe the stationary distribution of the stoned inhomogeneous TASEP from \cite[Section~6]{Def}. In that Markov chain, stones of densities $1$ and $2$ travel around the ring according to an auxiliary TASEP. When two stones swap positions, they send a signal to the particles occupying the corresponding sites. Each stone of density $1$ carries a probability in $[0,1)$ that its signals reach the particles. At least one of these probabilities is positive.

Fix a stone configuration. For $c\in[n]$, let $\theta_c$ be the probability carried by the stone at site $c$, where $\theta_c=0$ if that stone has density $2$. In \cite{Def}, a particle with a larger label $k$ that receives a signal jumps over a particle with a smaller label with probability $a_k$. After we replace each label $k$ by $n+1-k$ and set $x_{n+1-k}=a_k$ for $2\leq k\leq n$, \cite[Theorem~6.2]{Def} tells us that the stationary probability that the particles form $w$ while the stones occupy the given configuration is proportional to
\[G_w(\bx,\zer;-\theta_1,\ldots,-\theta_n),\]
where the constant of proportionality does not depend on the state. Indeed, the spectral parameter at site $c$ is $1/\theta_c$ when $\theta_c>0$ and tends to infinity otherwise. Dividing the numerator and denominator in the stationary distribution formula by the product of the $(n-1)$-th powers of the spectral parameters gives precisely the substitution in \eqref{eq:G}. Thus, if we expand this weight as a polynomial in $-\theta_1,\ldots,-\theta_n$, then each coefficient is the product of $\eta_w(\bx,\zer)$ and a Schubert-positive polynomial by \cref{thm:marks}. Since at least one stone has density $2$, the Markov chain only detects the coefficients $[\bt^\gamma]G_w(\bx,\zer;\bt)$ for which some $\gamma_c$ is $0$. 

\section{Future Directions}\label{sec:questions}

Let $w\in S_n$ begin with $1$, and write $\operatorname{des}(v)$ for the number of descents of a permutation $v$. By \cref{thm:main}, we can write
\[
 F_w=\sum_{\sigma,\tau\in S_\infty}c^w_{\sigma,\tau}\SSS_{\sigma}(\bx)\SSS_{\tau}(\bu)
\]
with $c^w_{\sigma,\tau}\in\ZZ_{\geq 0}$. In \cref{rem:coefficients}, we interpreted these integers as counts of flags. It would be interesting to find a combinatorial interpretation of them. For instance, what are the two objects counted by $c^{13524}_{13452,13542}=2$ in \cref{ex:coefficient}? Such an interpretation would also give a combinatorial formula for the steady state weights with both alphabets present, as requested by Kim and Williams \cite[Problem~11.1]{KW}.

Let us ask when the expansion is \dfn{multiplicity-free}, meaning that each $c^w_{\sigma,\tau}$ is either $0$ or $1$. If $\operatorname{des}(w^{-1})\leq 1$, then $F_w=\ssb{\pi}$ for some $\pi$ by \cite[Theorem~1.11]{KW}. In this case,
\[
 c^w_{\sigma,\tau}=
 \begin{cases}
  1&\text{if }\pi=\tau^{-1}\sigma\text{ and }\ell(\pi)=\ell(\tau)+\ell(\sigma),\\
  0&\text{otherwise}.
 \end{cases}
\]
Indeed, applying the divided differences that extract the coefficient of $\SSS_\sigma(\bx)$ and then setting $\bx=\zer$ gives $\SSS_{\sigma\pi^{-1}}(\bu)$ if $\ell(\pi\sigma^{-1})=\ell(\pi)-\ell(\sigma)$ and gives $0$ otherwise. We suspect that these are the only multiplicity-free cases.

\begin{conjecture}\label[conjecture]{conj:free}
If $\operatorname{des}(w^{-1})\geq 2$, then $c^w_{\sigma,\tau}\geq 2$ for some $\sigma,\tau\in S_\infty$.
\end{conjecture}

We have verified \cref{conj:free} for $n\leq 8$ using \eqref{eq:formula} and \eqref{eq:mlq}. The corresponding statement for one alphabet already fails for $w=13524$. Indeed, $\operatorname{des}(w^{-1})=2$, but $F_{13524}(\bx,\zer)$ is a sum of two distinct Schubert polynomials by \cref{ex:13524}.

\begin{question}\label[question]{ques:ordinary}
For which $w$ is the Schubert expansion of $F_w(\bx,\zer)$ multiplicity-free?
\end{question}

For $n\leq 7$, the answer is precisely the permutations $w$ with $\operatorname{des}(w^{-1})\leq 2$. Of the $1191$ permutations $w\in S_8$ beginning with $1$ and satisfying $\operatorname{des}(w^{-1})=2$, exactly six fail to have a multiplicity-free expansion. For example, if $w=14237568$ and $\sigma$ has Lehmer code $(1,5,6,6,2,2,1,0,0,0)$, then $c^w_{\sigma,\eid}=2$.

\section*{AI Usage and Formalization}
The proofs in this paper were generated through human-AI collaboration. The author used AxiomProver to formalize the results of this paper in Lean relative to standard existing literature. The Lean code is available at \url{https://github.com/AxiomMath/TasepSchubert}.


\begin{thebibliography}{99}

\bibitem{AM}
C. Arita and K. Mallick. Matrix product solution of an inhomogeneous multi-species TASEP. \emph{J. Phys. A}, {\bf 46} (2013), 085002. \href{https://doi.org/10.1088/1751-8113/46/8/085002}{doi:10.1088/1751-8113/46/8/085002}.

\bibitem{AL}
A. Ayyer and S. Linusson. An inhomogeneous multispecies TASEP on a ring. \emph{Adv. in Appl. Math.}, {\bf 57} (2014), 21--43. \href{https://doi.org/10.1016/j.aam.2014.02.001}{doi:10.1016/j.aam.2014.02.001}.

\bibitem{AMW}
A. Ayyer, J. Martin, and L. Williams. The inhomogeneous $t$-PushTASEP and Macdonald polynomials at $q=1$. \emph{Ann. Inst. Henri Poincar\'e D Comb. Phys. Interact.} (2025), published online first. \href{https://doi.org/10.4171/AIHPD/210}{doi:10.4171/AIHPD/210}. \href{https://arxiv.org/abs/2403.10485}{arXiv:2403.10485}.

\bibitem{Br}
M. Brion. Lectures on the geometry of flag varieties. In \emph{Topics in Cohomological Studies of Algebraic Varieties}, Trends Math., Birkh\"auser (2005), 33--85. \href{https://arxiv.org/abs/math/0410240}{arXiv:math/0410240}.

\bibitem{Can}
L. Cantini. Inhomogenous multispecies TASEP on a ring with spectral parameters. \emph{Preprint} (2016), \href{https://arxiv.org/abs/1602.07921}{arXiv:1602.07921}.

\bibitem{Can17}
L. Cantini. Asymmetric simple exclusion process with open boundaries and Koornwinder polynomials. \emph{Ann. Henri Poincar\'e}, {\bf 18} (2017), 1121--1151. \href{https://arxiv.org/abs/1506.00284}{arXiv:1506.00284}.

\bibitem{CGdGW}
L. Cantini, A. Garbali, J. de Gier, and M. Wheeler. Koornwinder polynomials and the stationary multi-species asymmetric exclusion process with open boundaries. \emph{J. Phys. A}, {\bf 49} (2016), 444002. \href{https://arxiv.org/abs/1607.00039}{arXiv:1607.00039}.

\bibitem{CdGW}
L. Cantini, J. de Gier, and M. Wheeler. Matrix product formula for Macdonald polynomials. \emph{J. Phys. A}, {\bf 48} (2015), 384001. \href{https://arxiv.org/abs/1505.00287}{arXiv:1505.00287}.

\bibitem{CMW}
S. Corteel, O. Mandelshtam, and L. Williams. From multiline queues to Macdonald polynomials via the exclusion process. \emph{Amer. J. Math.}, {\bf 144} (2022), 395--436. \href{https://arxiv.org/abs/1811.01024}{arXiv:1811.01024}.

\bibitem{CW}
S. Corteel and L. K. Williams. Macdonald--Koornwinder moments and the two-species exclusion process. \emph{Selecta Math.}, {\bf 24} (2018), 2275--2317. \href{https://arxiv.org/abs/1505.00843}{arXiv:1505.00843}.

\bibitem{Def}
C. Defant. Random combinatorial billiards and stoned exclusion processes. \emph{Preprint} (2024), \href{https://arxiv.org/abs/2406.07858}{arXiv:2406.07858}.

\bibitem{FM}
P. A. Ferrari and J. B. Martin. Stationary distributions of multi-type totally asymmetric exclusion processes. \emph{Ann. Probab.}, {\bf 35} (2007), 807--832. \href{https://doi.org/10.1214/009117906000000944}{doi:10.1214/009117906000000944}.

\bibitem{Ful}
W. Fulton. \emph{Intersection Theory}. Second edition, Ergebnisse der Mathematik und ihrer Grenzgebiete (3), {\bf 2}, Springer (1998).

\bibitem{KW}
D. Kim and L. K. Williams. Schubert polynomials, the inhomogeneous TASEP, and evil-avoiding permutations. \emph{Int. Math. Res. Not. IMRN}, {\bf 2023} (2023), 8143--8211. \href{https://doi.org/10.1093/imrn/rnac083}{doi:10.1093/imrn/rnac083}. \href{https://arxiv.org/abs/2106.13378}{arXiv:2106.13378}.

\bibitem{KM}
A. Knutson and E. Miller. Gr\"obner geometry of Schubert polynomials. \emph{Ann. of Math.}, {\bf 161} (2005), 1245--1318. \href{https://arxiv.org/abs/math/0110058}{arXiv:math/0110058}.

\bibitem{LW}
T. Lam and L. Williams. A Markov chain on the symmetric group which is Schubert positive? \emph{Exp. Math.}, {\bf 21} (2012), 189--192. \href{https://arxiv.org/abs/1102.4406v2}{arXiv:1102.4406v2}.

\bibitem{Man}
L. Manivel. \emph{Symmetric Functions, Schubert Polynomials and Degeneracy Loci}. SMF/AMS Texts and Monographs, {\bf 6}, American Mathematical Society (2001).

\end{thebibliography}
\end{document}